\documentclass[11pt]{article}
\usepackage{amssymb,float,amsthm,hyperref,xcolor,amsmath,tipa}
\hypersetup{
    colorlinks,
    citecolor=violet,
    filecolor=blue,
    linkcolor=blue,
    urlcolor=violet
}
\usepackage{thmtools}
\usepackage{diagbox}

\newtheorem{theorem}{Theorem}[section]
\newtheorem{lemma}[theorem]{Lemma}
\newtheorem{corollary}[theorem]{Corollary}

\theoremstyle{definition}
\newtheorem{remark}[theorem]{Remark}

\newtheorem{oproblem}[theorem]{Open Problem}

\usepackage[margin=1in]{geometry}
\counterwithin{figure}{section}

\title{Off-diagonal Rado numbers for equations with unit fractions}
\author{Collier Gaiser\thanks{Department of Mathematics, Community College of Aurora, Aurora, CO 80011,  United States of America. Email: {\tt colliergaiser@gmail.com}}
\and 
Mykyta Zavhorodko\thanks{Community College of Aurora, Aurora, CO 80011, United States of America. Email: {\tt mykytaa@outlook.com}}
}
\date{}
\begin{document}
\maketitle

\maketitle
\begin{abstract}
For all positive integers $k,\ell\geq2$, let $\mathcal{L}_k$ be the equation $\sum_{i=1}^kx_i=x_{k+1}$ and $\mathcal{U}_\ell$ be the equation $\sum_{i=1}^\ell1/x_i=1/x_{\ell+1}$. For any two equations $\mathcal{E}_1$ and $\mathcal{E}_2$, let $f(\mathcal{E}_1,\mathcal{E}_2)$ be the smallest positive integer $n$, if exists, such that for every $2$-coloring of $\{1,2,\ldots,n\}$ with the colors Red and Blue, there is a Red solution to $\mathcal{E}_1$ or a Blue solution to $\mathcal{E}_2$, where the variables are not necessarily distinct. Robertson and Schaal proved that $f(\mathcal{L}_k,\mathcal{L}_\ell)=k\ell+k-1$ for $3\leq k\leq\ell$. In this paper, we first show that $f(\mathcal{U}_k,\mathcal{U}_\ell)$ and $f(\mathcal{L}_k,\mathcal{U}_\ell)$ exist for all $k\geq2$ and $\ell\geq2$. We then show that $f(\mathcal{U}_k,\mathcal{U}_\ell)=f(\mathcal{L}_k,\mathcal{U}_\ell)=k\ell^2$ whenever $\ell\geq2$ and $k$ is sufficiently large relative to $\ell$. We also show that $f(\mathcal{L}_k,\mathcal{U}_\ell)\leq 3k\ell$ when $k\geq4$ and $\ell$ is sufficiently large relative to $k$.

\end{abstract}


\maketitle

\section{Introduction}
Throughout this paper, let $\mathbb{N}=\{1,2,\ldots\}$ be the set of positive integers and, for all $a,b\in\mathbb{N}$ with $a\leq b$, let $[a,b]=\{x\in\mathbb{N}:a\leq x\leq b\}$. For $k,\ell\in\mathbb{N}\backslash\{1\}$, let $\mathcal{L}_k$ be the equation
\[
x_1+x_2+\cdots+x_k=x_{k+1}
\]
and $\mathcal{U}_\ell$ be the equation
\[
\frac{1}{x_1}+\frac{1}{x_2}+\cdots+\frac{1}{x_\ell}=\frac{1}{x_{\ell+1}},
\]
where the variables are not necessarily distinct.

For any $r\in\mathbb{N}$, an $r$-coloring of $\mathbb{N}$ is a function
\[
\Delta:\mathbb{N}\to[1,r],
\]
and a solution to an equation $\mathcal{E}$ in $\mathbb{N}$ is called monochromatic if there exists $i\in[1,r]$ such that $\Delta(a)=i$ for all the integers $a$ in this solution.  For an equation $\mathcal{E}$, let $f_r(\mathcal{E})$ be the smallest $n$, if exists, such that every $r$-coloring of $[1,n]$ has a monochromatic solution to $\mathcal{E}$. 

Schur \cite{Schur1916} proved the existence of $f_r(\mathcal{L}_2)$ for all $r\in\mathbb{N}$ and it is a standard exercise in arithmetic Ramsey theory to show that $f_2(\mathcal{L}_2)=5$ \cite[Chapter 8]{LR2014}). Rado's theorem \cite{Rado1933} generalizes Schur's result to systems of homogeneous linear equations and one of the consequences is the existence of $f_r(\mathcal{L}_k)$ for all $r,k\in\mathbb{N}$. Currently, we know that $f_2(\mathcal{L}_k)=k^2+k-1$ and $f_3(\mathcal{L}_k)=k^3+2k^2-2$ for all $k\geq2$ \cite{BMRS2019}.

While discussing problems on unit fractions, Erd\H{o}s and Graham \cite[p.~37]{EG1980} asked the existence of $f_r(\mathcal{U}_2)$. Lefmann \cite{Lefmann1991}, and, independently, Brown and R\"{o}dl \cite{BR1991} answered this question in the affirmative. Myers and Parrish \cite[p.~12]{MP2018} first observed that $f_2(\mathcal{U}_2)=60$. The results of Lefmann, Brown, and R\"{o}dl also imply the existence of $f_r(\mathcal{U}_k)$. The first author and Ramezanpour \cite{GR2026} recently proved that $f_2(\mathcal{U}_k)\geq3k^2$ for all $k\geq3$ and $f_2(\mathcal{U}_k)=3k^2$ if $k=3\cdot2^m$ for some $m\in\mathbb{N}$. In an earlier paper \cite{Gaiser2024}, improving a result of Brown and R\"{o}dl \cite{BR1991}, the first author proved a cubic upper bound for $f_2(\mathcal{U}_k)$ that holds for all $k\geq2$. Finding a quadratic upper bound for $f_2(\mathcal{U}_k)$, if exists, for all sufficiently large $k$ is an interesting open question.

Generalizing Rado's single equation theorem \cite[p.~255]{LR2014}, Robertson and Schaal \cite{RS2001} initiated the study of off-diagonal Rado numbers. For any two equations $\mathcal{E}_1$ and $\mathcal{E}_2$, let $f(\mathcal{E}_1,\mathcal{E}_2)$ denote the smallest positive integer $n$, if exists, such that for every $2$-coloring of $[1,n]$ with the colors Red and Blue, there is a Red solution to $\mathcal{E}_1$ or a Blue solution to $\mathcal{E}_2$. Robertson and Schaal \cite{RS2001} completely determined $f(\mathcal{L}_k,\mathcal{L}_\ell)$; in particular, they showed that $f(\mathcal{L}_k,\mathcal{L}_\ell)=k\ell+k-1$ if $3\leq k\leq \ell$. Off-diagonal Rado numbers have recently been studied for other equations \cite{ABCN2027,MR2007,YX2015} and for $\mathcal{L}_k$ with more colors \cite{AS2016,SM2026}. 

In this paper, we study off-diagonal Rado numbers $f(\mathcal{U}_k,\mathcal{U}_\ell)$ and $f(\mathcal{L}_k,\mathcal{U}_\ell)$. We first show that $f(\mathcal{U}_k,\mathcal{U}_\ell)$ and $f(\mathcal{L}_k,\mathcal{U}_\ell)$ exist for all $k,\ell\geq2$. We then determine $f(\mathcal{U}_k,\mathcal{U}_\ell)$ and $f(\mathcal{L}_k,\mathcal{U}_\ell)$ when either $k$ or $\ell$ is sufficiently large relative to the other. Surprisingly, we have $f(\mathcal{U}_k,\mathcal{U}_\ell)=f(\mathcal{L}_k,\mathcal{U}_\ell)=k\ell^2$ whenever $\ell\geq2$ and $k$ is sufficiently large relative to $\ell$. Due to symmetry, we also have $f(\mathcal{U}_k,\mathcal{U}_\ell)=k^2\ell$ whenever $k\geq2$ and $\ell$ is sufficiently large relative to $k$; in contrast, we show that $f(\mathcal{L}_k,\mathcal{U}_\ell)\leq 3k\ell$ when $k\geq4$ and $\ell$ is sufficiently large relative to $k$.

The rest of this paper is organized as follows. In Section~\ref{Section:Existence}, we prove the existence of $f(\mathcal{U}_k,\mathcal{U}_\ell)$ and $f(\mathcal{L}_k,\mathcal{U}_\ell)$. In Section~\ref{Section:Large_k}, we determine $f(\mathcal{U}_k,\mathcal{U}_\ell)$ and $f(\mathcal{L}_k,\mathcal{U}_\ell)$ when $k$ is sufficiently large. Bounds for $f(\mathcal{L}_k,\mathcal{U}_\ell)$ for sufficiently large $\ell$ are studied in Section~\ref{Section:Large_l}. Finally, we pose two open problems in Section~\ref{Section:Concluding}.

\section{The Existence of $f(\mathcal{U}_k,\mathcal{U}_\ell)$ and $f(\mathcal{L}_k,\mathcal{U}_\ell)$}\label{Section:Existence}
We first prove the existence of $f(\mathcal{U}_k,\mathcal{U}_\ell)$. To do this, we use a generalization of Rado's single equation theorem \cite[p.~255]{LR2014}.
\begin{theorem}[\cite{LR2014}]\label{Theorem:Off-Diagonal_Rado}
    Let $r\in\mathbb{N}$. For $j\in[1,r]$, let $n_j\in\mathbb{N}\backslash\{1\}$ and let $\mathcal{E}_j$ represent the equation $\sum_{i=1}^{n_j}c_{j,i}x_i=0$, where $c_{j,i}$ is a constant for all $j\in[1,r]$ and $i\in[1,n_j]$. If, for each $j\in[1,r]$, there exists a nonempty subset of the constants $\left\{c_{j,i}:i\in[1,n_j]\right\}$ that sums to $0$, then there is a least positive integer $n$ so that for every $r$-coloring of $[1,n]$, there exists $t\in[1,r]$ such that $\mathcal{E}_t$ has a solution of color $t$.
\end{theorem}

A direct application of an argument used by Lefmann \cite{Lefmann1991}, Brown, and R\"{o}dl \cite{BR1991} gives us the following result on equations with unit fractions. For completeness, we present a short proof of this result.

\begin{corollary}\label{Corollary:OffDiagonal_UnitFractions}\label{Theorem:Off-Diagonal_Unit_Fractions}
    Let $r\in\mathbb{N}$. For $j\in[1,r]$, let $n_j\in\mathbb{N}\backslash\{1\}$ and let $\mathcal{E}_j$ represent the equation $\sum_{i=1}^{n_j}c_{j,i}/x_i=0$, where $c_{j,i}$ is a constant for all $j\in[1,r]$ and $i\in[1,n_j]$. If, for each $j\in[1,r]$, there exists a nonempty subset of the constants $\left\{c_{j,i}:i\in[1,n_j]\right\}$ that sums to $0$, then there is a least positive integer $n$ so that for every $r$-coloring of $[1,n]$, there exists $t\in[1,r]$ such that $\mathcal{E}_t$ has a solution of color $t$.
\end{corollary}
\begin{proof}
    Suppose, for each $j\in[1,r]$, there exists a nonempty subset of the constants $\left\{c_{j,i}:i\in[1,n_j]\right\}$ that sums to $0$. For each $j\in[1,r]$, let let $\mathcal{E}_j'$ represent the equation $\sum_{i=1}^{n_j}c_{j,i}x_i=0$. By Theorem~\ref{Theorem:Off-Diagonal_Rado}, there is a least positive integer $m$ so that for every $r$-coloring of $[1,m]$, there exists $t\in[1,r]$ such that $\mathcal{E}_t'$ has a solution of color $t$. Let $L$ be the least common multiple of the integers in $[1,m]$. We will show that for every $r$-coloring of $[1,L]$, there exists $t\in[1,r]$ such that $\mathcal{E}_t$ has a solution of color $t$.

    Let
    \[
    \Delta:[1,L]\to[1,r]
    \]
    be an $r$-coloring. Consider the $r$-coloring
    \[
    \bar{\Delta}:[1,m]\to[1,r]
    \]
    such that $\bar{\Delta}(a)=\Delta(L/a)$ for all $a\in[1,m]$. By the definition of $m$, there exists $t\in[1,r]$ and $a_1,a_2,\ldots,a_{n_t}\in[1,m]$ such that $\bar{\Delta}(a_1)=\bar{\Delta}(a_2)=\cdots=\bar{\Delta}(a_{n_t})=t$ and $\sum_{i=1}^{n_t}c_{t,i}a_i=0$. It follows that $\Delta(L/a_1)=\Delta(L/a_2)=\cdots=\Delta(L/a_{n_t})=t$ and $\sum_{i=1}^{n_t}c_{t,i}/(L/a_i)=0$. This proves that, for the $r$-coloring $\Delta$, there exists $t\in[1,r]$ such that $\mathcal{E}_t$ has a solution of color $t$.
\end{proof}

As a special case, we have the existence of $f(\mathcal{U}_k,\mathcal{U}_\ell)$.

\begin{corollary}
    The off-diagonal Rado numbers $f(\mathcal{U}_k,\mathcal{U}_\ell)$ exist for all $k,\ell\in\mathbb{N}\backslash\{1\}$.
\end{corollary}

Now we prove the existence of $f(\mathcal{L}_k,\mathcal{U}_\ell)$. We start with an observation on the symmetry of the existence of $f(\mathcal{L}_k,\mathcal{U}_\ell)$. The proof of this result involves a similar argument to that used in the proof of Corollary~\ref{Theorem:Off-Diagonal_Unit_Fractions} and the difference is that the induced coloring has the colors in the original coloring swapped.

\begin{lemma}\label{Lemma:Symmetry}
Let $k,\ell\in\mathbb{N}\backslash\{1\}$. If $f(\mathcal{L}_k,\mathcal{U}_\ell)$ exists, then $f(\mathcal{L}_\ell,\mathcal{U}_k)$ exists.
\end{lemma}
\begin{proof}
    Write $f(\mathcal{L}_k,\mathcal{U}_\ell)=m$. Let $L$ be the least common multiple of the integers in $[1,m]$. We will show that for every $2$-coloring of $[1,L]$ with colors Red and Blue, there is a Red solution to $\mathcal{L}_\ell$ or a Blue solution to $\mathcal{U}_k$. 
    
    Let 
    \[
    \Delta:[1,L]\to\{R,B\}
    \]
    be a $2$-coloring. If $\Delta$ has a Red solution to $\mathcal{L}_\ell$, then we are done. Suppose $\Delta$ does not have a Red solution to $\mathcal{L}_\ell$. We need to show that $\Delta$ has a Blue solution to $\mathcal{U}_k$. Let \[
    \bar{\Delta}:[1,m]\to\{R,B\}\] such that, for all $a\in[1,m]$, we have $\bar{\Delta}(a)=R$ if $\Delta(L/a)=B$ and $\bar{\Delta}(a)=B$ if $\Delta(L/a)=R$. Notice that $\bar{\Delta}$ does not have a Blue solution to $\mathcal{U}_\ell$. To see this, suppose, by way of contradiction, that $a_1,a_2,\ldots,a_{\ell+1}\in[1,m]$ such that $1/a_1+1/a_2+\cdots+1/a_\ell=1/a_{\ell+1}$ and $\bar{\Delta}(a_1)=\bar{\Delta}(a_2)=\cdots=\bar{\Delta}(a_{\ell+1})=B$, then $\Delta(L/a_1)=\Delta(L/a_2)=\cdots=\Delta(L/a_{\ell+1})=R$ and
    \[
    \frac{L}{a_1}+\frac{L}{a_2}+\cdots+\frac{L}{a_\ell}=\frac{L}{a_{\ell+1}}.
    \]
    It follows that $\Delta$ has a Red solution to $\mathcal{L}_\ell$, which is a contradiction. 
    
    Since $f(\mathcal{L}_k,\mathcal{U}_\ell)=m$, we see that $\bar{\Delta}$ has a Red solution to $\mathcal{L}_k$. That is, there exist $b_1,b_2,\ldots,b_{k+1}\in[1,m]$ such that $b_1+b_2+\cdots+b_k=b_{k+1}$ and $\bar{\Delta}(b_1)=\bar{\Delta}(b_2)=\cdots=\bar{\Delta}(b_{k+1})=R$. Then we have $\Delta(L/b_1)=\Delta(L/b_2)=\cdots=\Delta(L/b_{k+1})=B$ and
    \[
    \frac{1}{L/b_1}+\frac{1}{L/b_2}+\cdots+\frac{1}{L/b_k}=\frac{1}{L/b_{k+1}}.
    \]
    It follows that $\Delta$ has a Blue solution to $\mathcal{U}_k$.
\end{proof}

Next, we prove the existence of $f(\mathcal{L}_k,\mathcal{U}_\ell)$ for $k\geq6$. This is done by providing an upper bound for $f(\mathcal{L}_k,\mathcal{U}_\ell)$. 

\begin{lemma}\label{Lemma:kgeq6}
    Let $k\in\mathbb{N}\backslash[1,5]$ and $\ell\in\mathbb{N}\backslash\{1\}$. We have $f(\mathcal{L}_k,\mathcal{U}_\ell)\leq k(k+10)\ell$.
\end{lemma}
\begin{proof}
It suffices to show that for every $2$-coloring of $[1,k(k+10)\ell]$ with colors Red and Blue, there is a Red solution to $\mathcal{L}_k$ or a Blue solution to $\mathcal{U}_\ell$.

Suppose, by way of contradiction, that the $2$-coloring
\[
\Delta:[1,k(k+10)\ell]\to\{R,B\}
\]
has no Red solution to $\mathcal{L}_k$ and no Blue solution to $\mathcal{U}_\ell$. Notice that, for any $a\in\mathbb{N}$ with $ka\leq k(k+10)\ell$, we have $\Delta(a)=B$ or $\Delta(ka)=B$; and, for any $b\in\mathbb{N}$ with $\ell b\leq k(k+10)\ell$, we have $\Delta(b)=R$ or $\Delta(\ell b)=R$. There are two cases depending on $\Delta(1)$.

\textbf{Case 1}: $\Delta(1)=B$. Then we have $\Delta(\ell)=R$, $\Delta(k\ell)=B$, $\Delta(k)=R$, $\Delta(k^2)=B$, and $\Delta(k^2\ell)=R$. Since
\[
\underbrace{(k+1)\ell+\cdots+(k+1)\ell}_{k-1\text{ times}}+\ell=k^2\ell,
\]
we have $\Delta((k+1)\ell)=B$. It follows that $\Delta(k+1)=R$, $\Delta(k(k+1))=B$, and $\Delta(k(k+1)\ell)=R$. Since
\[
\underbrace{k+\cdots+k}_{k-1\text{ times}}+(k+1)=k^2+1,
\]
we have $\Delta(k^2+1)=B$ and hence $\Delta((k^2+1)\ell)=R$. Now since
\[
(k^2+1)\ell+\underbrace{\ell+\cdots+\ell}_{k-1\text{ times}}=k(k+1)\ell,
\]
we have a Red solution to $\mathcal{L}_k$, which is a contradiction.

\textbf{Case 2}: $\Delta(1)=R$. Then we have $\Delta(k)=B$, $\Delta(k\ell)=R$, $\Delta(k^2\ell)=B$, and $\Delta(k^2)=R$. Since
\[
\underbrace{(k+1)+\cdots+(k+1)}_{k-1\text{ times}}+1=k^2,
\]
we have $\Delta(k+1)=B$. Since
\[
\frac{1}{k+1}+\underbrace{\frac{1}{k(k+1)(\ell-1)}+\cdots+\frac{1}{k(k+1)(\ell-1)}}_{\ell-1\text{ times}}=\frac{1}{k},
\]
we have $\Delta(k(k+1)(\ell-1))=R$ and hence $\Delta((k+1)(\ell-1))=B$. Since
\[
\frac{1}{k(k+1)}+\underbrace{\frac{1}{(k+1)(\ell-1)}+\cdots+\frac{1}{(k+1)(\ell-1)}}_{\ell-1\text{ times}}=\frac{1}{k},
\]
we have $\Delta(k(k+1))=R$. Since
\[
\underbrace{1+\cdots+1}_{k-2\text{ times}}+2+k^2=k(k+1),
\]
we have $\Delta(2)=B$ and hence $\Delta(2\ell)=R$, $\Delta(2k\ell)=B$, and $\Delta(2k)=R$.

\textit{Subcase 2.1}: $k$ is odd. Since
\[
\underbrace{1+\cdots+1}_{(k-1)/2\text{ times}}+\underbrace{2k+\cdots+2k}_{(k-1)/2\text{ times}}+\frac{k+1}{2}=k^2,
\]
we have $\Delta((k+1)/2)=B$. Since
\[
\frac{1}{k+1}+\underbrace{\frac{1}{(k+1)(\ell-1)}+\cdots+\frac{1}{(k+1)(\ell-1)}}_{\ell-1\text{ times}}=\frac{1}{(k+1)/2},
\]
we have Blue solution to $\mathcal{U}_\ell$, which is a contradiction.

\textit{Subcase 2.2}: $k$ is even. Since
\[
\underbrace{1+\cdots+1}_{k/2\text{ times}}+\frac{3k}{2}+\underbrace{2k+\cdots+2k}_{k/2-1\text{ times}}=k^2,
\]
we have $\Delta(3k/2)=B$. Since
\[
\frac{1}{3k/2}+\underbrace{\frac{1}{3k(\ell-1)}+\cdots+\frac{1}{3k(\ell-1)}}_{\ell-1\text{ times}}=\frac{1}{k},
\]
we have $\Delta(3k(\ell-1))=R$ and hence $\Delta(3(\ell-1))=B$. Since
\[
\frac{1}{6}+\underbrace{\frac{1}{3(\ell-1)}+\cdots+\frac{1}{3(\ell-1)}}_{\ell-1\text{ times}}=\frac{1}{2},
\]
we have $\Delta(6)=R$. Since
\[
\underbrace{1+\cdots+1}_{k-2\text{ times}}+6+6=k+10,
\]
we have $\Delta(k+10)=B$. It follows that $\Delta((k+10)\ell)=R$, $\Delta(k(k+10)\ell)=B$, and $\Delta(k(k+10))=R$. Now since
\[
\underbrace{1+\cdots+1}_{k-6\text{ times}}+6+2k+2k+2k+2k+k(k+1)=k(k+10),
\]
we have a Red solution to $\mathcal{L}_k$, which is a contradiction.
\end{proof}

\begin{table}[H]
\renewcommand{\arraystretch}{1.5}
\centering
\begin{tabular}{|c|c|c|c|c|}
\hline
$\ell$&2&3&4&5\\\hline
$f(\mathcal{L}_2,\mathcal{U}_\ell)$&10&&&\\\hline
$f(\mathcal{L}_3,\mathcal{U}_\ell)$&12&33&&\\\hline
$f(\mathcal{L}_4,\mathcal{U}_\ell)$&16&36&60&\\\hline
$f(\mathcal{L}_5,\mathcal{U}_\ell)$&20&45&80&90\\\hline
\end{tabular}
\caption{Off diagonal Rado numbers $f(\mathcal{L}_k,\mathcal{U}_\ell)$ for $2\leq\ell\leq k\leq5$}\label{Table1}
\end{table}

\begin{theorem}
    The off-diagonal Rado numbers $f(\mathcal{L}_k,\mathcal{U}_\ell)$ exist for all $k,\ell\in\mathbb{N}\backslash\{1\}$.
\end{theorem}
\begin{proof}
By Lemma~\ref{Lemma:kgeq6}, the off-diagonal Rado numbers $f(\mathcal{L}_k,\mathcal{U}_\ell)$ exist for all $k\in\mathbb{N}\backslash[1,5]$ and $\ell\in\mathbb{N}\backslash\{1\}$. It remains to prove the existence of $f(\mathcal{L}_k,\mathcal{U}_\ell)$ for $k,\ell\in[2,5]$. By Lemma~\ref{Lemma:Symmetry}, it suffices to prove the existence of $f(\mathcal{L}_k,\mathcal{U}_\ell)$ for $2\leq\ell\leq k\leq5$. This is established by routine verification and the values are in Table~\ref{Table1}. This completes the proof of the existence of $f(\mathcal{L}_k,\mathcal{U}_\ell)$ for all $k,\ell\in\mathbb{N}\backslash\{1\}$.
\end{proof}

\section{Off-Diagonal Rado Numbers $f(\mathcal{U}_k,\mathcal{U}_\ell)$ and $f(\mathcal{L}_k,\mathcal{U}_\ell)$ for Large $k$}\label{Section:Large_k}
We start with a result that will be used to prove the lower bound for both $f(\mathcal{U}_k,\mathcal{U}_\ell)$ and $f(\mathcal{L}_k,\mathcal{U}_\ell)$ when $k$ is sufficiently large relative to $\ell$.

\begin{lemma}\label{Lemma:BlueSetLower}
    Let $\ell\in\mathbb{N}\backslash\{1\}$. There exists $K\in\mathbb{N}$ such that if $k\geq K$, then the set
    \[
    [1,\ell-1]\cup[k\ell,k\ell^2-1]
    \]
    does not have a solution to $\mathcal{U}_\ell$.
\end{lemma}
\begin{proof}
    Let $\alpha=1$ when $\ell=2$ and
    \[
    \alpha=\min\left\{\frac{1}{a_1}-\frac{1}{a_2}-\cdots-\frac{1}{a_j}>0:j\in[2,\ell],a_1,a_2,\ldots,a_j\in[1,\ell-1]\right\}
    \]
    when $\ell\geq3$. Set $K=\max\{\lceil1/\alpha\rceil,\ell\}$. Suppose $k\geq K$. Let $a_1,a_2,\ldots,a_{\ell+1}\in[1,\ell-1]\cup[k\ell,k\ell^2-1]$ with $a_1\leq a_2\leq\cdots\leq a_{\ell+1}$. We will show that $1/a_1\neq\sum_{i=2}^{\ell+1}1/a_i$. We split the rest of the proof into four cases.

\textbf{Case 1}: $a_{\ell+1}\leq\ell-1$. Then we have
\[
\sum_{i=2}^{\ell+1}\frac{1}{a_i}\geq\frac{\ell}{\ell-1}>\frac{1}{a_1}.
\]

\textbf{Case 2}: $a_1\leq\ell-1$ and $a_2\geq k\ell$. Then we have
\[
\sum_{i=2}^{\ell+1}\frac{1}{a_i}\leq\frac{\ell}{k\ell}=\frac{1}{k}\leq\frac{1}{\ell}<\frac{1}{a_1}.
\]

\textbf{Case 3:} $a_1\geq k\ell$. Then we have
\[
\sum_{i=2}^{\ell+1}\frac{1}{a_i}\geq\frac{\ell}{k\ell^2-1}>\frac{1}{k\ell}\geq\frac{1}{a_1}.
\]

\textbf{Case 4}: $a_j\leq\ell-1$ and $a_{j+1}\geq k\ell$ for some $j\in[2,\ell]$. When $\ell=2$, we have $j=2$ and $a_1=a_2=1$, and hence $1/a_1-1/a_2=0$. It follows that $1/a_1\neq\sum_{i=2}^{\ell+1}1/a_i$. Now suppose $\ell\geq3$. If $1/a_1-\sum_{i=2}^j1/a_j\leq0$, then we have $1/a_1-\sum_{i=2}^j1/a_j\neq \sum_{i=j+1}^{\ell+1}1/a_i$ and hence $1/a_1\neq\sum_{i=2}^{\ell+1}1/a_i$. Otherwise, by the definition of $\alpha$, we have $1/a_1-\sum_{i=2}^j1/a_j\geq\alpha$ and hence
\[
\sum_{i=j+1}^{\ell+1}\frac{1}{a_i}\leq\frac{(\ell+1)-j}{k\ell}\leq\frac{\ell+1-j}{\ell/\alpha}<\alpha\leq\frac{1}{a_1}-\sum_{i=2}^j\frac{1}{a_j},
\]
It follows that $\sum_{i=2}^{\ell+1}1/a_i<1/a_1$ if $1/a_1-\sum_{i=2}^j1/a_j>0$.

Since $1/a_1\neq\sum_{i=2}^{\ell+1}1/a_i$, the integers $a_1,a_2,\ldots,a_{\ell+1}$ do not form a solution to $\mathcal{U}_\ell$. Therefore, $[1,\ell-1]\cup[k\ell,k\ell^2-1]$ does not have a solution to $\mathcal{U}_\ell$.
\end{proof}

The next result establishes that $f(\mathcal{U}_k,\mathcal{U}_\ell)=k\ell^2$ for all large enough $k$.

\begin{theorem}\label{Theorem:U_kU_l}
Let $\ell\in\mathbb{N}\backslash\{1\}$. For all sufficiently large $k$ relative to $\ell$, we have $f(\mathcal{U}_k,\mathcal{U}_\ell)=k\ell^2$.
\end{theorem}

\begin{proof}
By Lemma \ref{Lemma:BlueSetLower}, there exists $K$ such that, for all $k\geq K$, the set $[1,\ell-1]\cup[k\ell,k\ell^2-1]$ does not have a solution to $\mathcal{U}_\ell$. Let $K'=\max\{K,\ell^3\}$. We will show that $f(\mathcal{U}_k,\mathcal{U}_\ell)=k\ell^2$ for all $k\geq K'$.

Let $k\geq K'$. We first prove that $f(\mathcal{U}_k,\mathcal{U}_\ell)\geq k\ell^2$. To prove this, it suffices to construct a $2$-coloring of $[1,k\ell^2-1]$ with colors Red and Blue that has no Red solution to $\mathcal{U}_k$ and no Blue solution to $\mathcal{U}_\ell$. Let
\[\chi:[1,k\ell^2-1]\to\{R,B\}\]
such that $\chi(a)=R$ for all $a\in[\ell,k\ell-1]$ and $\chi(a)=B$ for all $a\in[1,\ell-1]\cup[k\ell,k\ell^2-1]$. By Lemma \ref{Lemma:BlueSetLower}, the coloring $\chi$ does not have a Blue solution to $\mathcal{U}_\ell$. To show that $\chi$ does not have a Red solution to $\mathcal{U}_k$, let $a_1,a_2,\ldots,a_{k+1}\in[\ell,k\ell-1]$ with $a_1\leq a_2\leq\cdots\leq a_{k+1}$. Then we have
\[
\sum_{i=2}^{k+1}\frac{1}{a_i}\geq\frac{k}{k\ell-1}>\frac{1}{\ell}\geq\frac{1}{a_1}
\]
and hence $\chi$ does not have a Red solution to $\mathcal{U}_k$. This completes the proof that $f(\mathcal{U}_k,\mathcal{U}_\ell)\geq k\ell^2$.

Now we prove that $f(\mathcal{U}_k,\mathcal{U}_\ell)\leq k\ell^2$. Suppose, by way of contradiction, that the coloring \[\Delta:[1,k\ell^2]\to\{R,B\}\] has no Red solution to $\mathcal{U}_k$ and no Blue solution to $\mathcal{U}_\ell$. Notice that, for any $a\in\mathbb{N}$ with $ka\leq k\ell^2$, we have $\Delta(a)=B$ or $\Delta(ka)=B$; and, for any $b\in\mathbb{N}$ with $\ell b\leq k\ell^2$, we have $\Delta(b)=R$ or $\Delta(\ell b)=R$. We split the rest of the proof into two cases depending on $\Delta(1)$.

    \textbf{Case 1}: $\Delta(1)=B$. Then we have $\Delta(\ell)=R$, $\Delta(k\ell)=B$, and $\Delta(k\ell^2)=\Delta(k)=R$. Since
    \[
    \underbrace{\frac{1}{\ell^2(\ell+1)}+\cdots+\frac{1}{\ell^2(\ell+1)}}_{\ell^2-1\text{ times}}+\frac{1}{k}+\underbrace{\frac{1}{k\ell^2}+\cdots+\frac{1}{k\ell^2}}_{k-\ell^2\text{ times}}=\frac{1}{\ell},
    \]
    we have $\Delta(\ell^2(\ell+1))=B$ and hence $\Delta(\ell^3(\ell+1))=R$. Since
    \[
    \underbrace{\frac{1}{\ell^3(\ell+1)}+\cdots+\frac{1}{\ell^3(\ell+1)}}_{\ell^3-\ell\text{ times}}+\underbrace{\frac{1}{k}+\cdots+\frac{1}{k}}_{\ell\text{ times}}+\underbrace{\frac{1}{k\ell^2}+\cdots+\frac{1}{k\ell^2}}_{k-\ell^3\text{ times}}=\frac{1}{\ell},
    \]
    we have a Red solution to $\mathcal{U}_k$, which is a contradiction.

    \textbf{Case 2}: $\Delta(1)=R$. Then we have $\Delta(k)=B$, $\Delta(k\ell)=R$, $\Delta(\ell)=B$, and $\Delta(\ell^2)=R$. Since
    \[
    \underbrace{\frac{1}{\ell^2}+\cdots+\frac{1}{\ell^2}}_{\ell^2-1\text{ times}}+\underbrace{\frac{1}{\ell^2(k-\ell^2+1)}+\cdots+\frac{1}{\ell^2(k-\ell^2+1)}}_{k-\ell^2+1\text{ times}}=\frac{1}{1},
    \]
    we have $\Delta(\ell^2(k-\ell^2+1))=B$ and hence $\Delta(\ell(k-\ell^2+1))=R$. Since
    \[
    \underbrace{\frac{1}{\ell(\ell+1)}+\cdots+\frac{1}{\ell(\ell+1)}}_{\ell^2-1\text{ times}}+\underbrace{\frac{1}{\ell(k-\ell^2+1)}+\cdots+\frac{1}{\ell(k-\ell^2+1)}}_{k-\ell^2+1}=\frac{1}{1},
    \]
    we have $\Delta(\ell(\ell+1))=B$ and hence $\Delta(\ell^2(\ell+1))=R$. Since
    \[
    \underbrace{\frac{1}{\ell^2}+\cdots+\frac{1}{\ell^2}}_{\ell^2-\ell-1\text{ times}}+\underbrace{\frac{1}{\ell^3}+\cdots+\frac{1}{\ell^3}}_{\ell\text{ times}}+\underbrace{\frac{1}{\ell(k-\ell^2+1)}+\cdots+\frac{1}{\ell(k-\ell^2+1)}}_{k-\ell^2+1\text{ times}}=\frac{1}{1},
    \]
    we have $\Delta(\ell^3)=B$ and hence $\Delta(\ell^4)=R$. Since
    \[
    \underbrace{\frac{1}{\ell^2(\ell+1)}+\cdots+\frac{1}{\ell^2(\ell+1)}}_{\ell^3-\ell\text{ times}}+\underbrace{\frac{1}{\ell(k-\ell^3+\ell)}+\cdots+\frac{1}{\ell(k-\ell^3+\ell)}}_{k-\ell^3+\ell\text{ times}}=\frac{1}{1},
    \]
    we have $\Delta(\ell(k-\ell^3+\ell))=B$ and hence $\Delta(\ell^2(k-\ell^3+\ell))=R$. Since
    \[
    \underbrace{\frac{1}{\ell^2}+\cdots+\frac{1}{\ell^2}}_{\ell^2-\ell\text{ times}}+\underbrace{\frac{1}{\ell^4}+\cdots+\frac{1}{\ell^4}}_{\ell^3-\ell^2\text{ times}}+\underbrace{\frac{1}{\ell^2(k-\ell^3+\ell)}+\cdots+\frac{1}{\ell^2(k-\ell^3+\ell)}}_{k-\ell^3+\ell\text{ times}}=\frac{1}{1},
    \]
    we have a Red solution to $\mathcal{U}_k$, which is a contradiction.
\end{proof}

Now we prove a similar result for $f(\mathcal{L}_k,\mathcal{U}_\ell)=k\ell^2$.

\begin{theorem}\label{Theorem:L_kU_l}
Let $\ell\in\mathbb{N}\backslash\{1\}$. For all sufficiently large $k$ relative to $\ell$, we have $f(\mathcal{L}_k,\mathcal{U}_\ell)=k\ell^2$.
\end{theorem}
\begin{proof}
By Lemma \ref{Lemma:BlueSetLower}, there exists $K$ such that, for all $k\geq K$, the set $[1,\ell-1]\cup[k\ell,k\ell^2-1]$ does not have a solution to $\mathcal{U}_\ell$. Let
\[
K'=\left\{\begin{array}{cc}
 10    &\text{ for }\ell=2,  \\
 \max\{K,2(\ell^2-\ell)\}&\text{ for }\ell\geq3.
\end{array}\right.
\]
We will show that $f(\mathcal{L}_k,\mathcal{U}_\ell)=k\ell^2$ for all $k\geq K'$.

Let $k\geq K'$. We first prove that $f(\mathcal{L}_k,\mathcal{U}_\ell)\geq k\ell^2$. To prove this, it suffices to construct a $2$-coloring of $[1,k\ell^2-1]$ with colors Red and Blue that has no Red solution to $\mathcal{L}_k$ and no Blue solution to $\mathcal{U}_\ell$. Let \[\chi:[1,k\ell^2-1]\to\{R,B\}\]
such that $\chi(a)=R$ for all $a\in[\ell,k\ell-1]$ and $\chi(a)=B$ for all $a\in[1,\ell-1]\cup[k\ell,k\ell^2-1]$. By Lemma \ref{Lemma:BlueSetLower}, the coloring $\chi$ does not have a Blue solution to $\mathcal{U}_\ell$. To show that $\chi$ does not have a Red solution to $\mathcal{L}_k$, let $a_1,a_2,\ldots,a_{k+1}\in[\ell,k\ell-1]$ with $a_1\leq a_2\leq\cdots\leq a_{k+1}$. Then we have
\[
\sum_{i=1}^{k}a_i\geq k\ell>a_{k+1}
\]
and hence $\chi$ does not have a Red solution to $\mathcal{L}_k$. This completes the proof that $f(\mathcal{U}_k,\mathcal{U}_\ell)\geq k\ell^2$.

Now we prove that $f(\mathcal{L}_k,\mathcal{U}_\ell)\leq k\ell^2$. Suppose, by way of contradiction, that \[\Delta:[1,k\ell^2]\to\{R,B\}\] is a $2$-coloring that has no Red solution to $\mathcal{L}_k$ and no Blue solution to $\mathcal{U}_\ell$. Notice that, for any $a\in\mathbb{N}$ with $ka\leq k\ell^2$, we have $\Delta(a)=B$ or $\Delta(ka)=B$; and, for any $b\in\mathbb{N}$ with $\ell b\leq k\ell^2$, we have $\Delta(b)=R$ or $\Delta(\ell b)=R$. There are three cases depending on $\Delta(1)$ and $\ell$.

    \textbf{Case 1}: $\Delta(1)=B$. Then we have $\Delta(\ell)=R$, $\Delta(k\ell)=B$, and $\Delta(k)=\Delta(k\ell^2)=R$. Since
    \[
    \underbrace{\ell+\cdots+\ell}_{k-2(\ell^2-\ell)\text{ times}}+\underbrace{k+\cdots+k}_{\ell^2-\ell\text{ times}}+\underbrace{2\ell+\cdots+2\ell}_{\ell^2-\ell}=k\ell^2
    \]
    and
    \[
    \underbrace{\ell+\cdots+\ell}_{k-(2\ell^2-\ell)\text{ times}}+\underbrace{k+\cdots+k}_{\ell^2-\ell\text{ times}}+\underbrace{(2\ell-1)+\cdots+(2\ell-1)}_{\ell^2}=k\ell^2,
    \]
    we have $\Delta(2\ell)=\Delta(2\ell-1)=B$ and hence $\Delta(2\ell^2)=\Delta((2\ell-1)\ell)=R$.

    If $k$ is even, then since
    \[
    \underbrace{\ell+\cdots+\ell}_{k/2\text{ times}}+\underbrace{(2\ell-1)\ell+\cdots+(2\ell-1)\ell}_{k/2\text{ times}}=k\ell^2,
    \]
    we have a Red solution to $\mathcal{L}_k$, which is a contradiction.

    If $k$ is odd, then since
    \[
    \underbrace{\ell+\cdots+\ell}_{(k+1)/2\text{ times}}+\underbrace{(2\ell-1)\ell+\cdots+(2\ell-1)\ell}_{(k-2\ell+1)/2\text{ times}}+\underbrace{2\ell^2+\cdots+2\ell^2}_{\ell-1\text{ times}}=k\ell^2,
    \]
    we have a Red solution to $\mathcal{L}_k$, which is a contradiction.

    \textbf{Case 2}: $\Delta(1)=R$ and $\ell=2$. Then $\Delta(k)=B$, $\Delta(2k)=R$, $\Delta(2)=B$, $\Delta(4)=R$, and $\Delta(4k)=B$. Since
    \[
    \underbrace{1+\cdots+1}_{k/2\text{ times}}+\underbrace{3+\cdots+3}_{k/2\text{ times}}=2k
    \]
    when $k$ is even, and 
    \[
    \underbrace{1+\cdots+1}_{(k+1)/2\text{ times}}+\underbrace{3+\cdots+3}_{(k-3)/2\text{ times}}+4=2k
    \]
    when $k$ is odd, we have $\Delta(3)=B$ and hence $\Delta(6)=R$. Since
    \[
    \underbrace{1+\cdots+1}_{2k/3\text{ times}}+\underbrace{4+\cdots+4}_{k/3\text{ times}}=2k
    \]
    when $k\equiv0\mod 3$, 
    \[
    \underbrace{1+\cdots+1}_{2(k+2)/3\text{ times}}+\underbrace{4+\cdots+4}_{(k-10)/3\text{ times}}+6+6=2k
    \]
    when $k\equiv 1\mod 3$, and
    \[
    \underbrace{1+\cdots+1}_{2(k+1)/3\text{ times}}+\underbrace{4+\cdots+4}_{(k-5)/3\text{ times}}+6=2k
    \]
    when $k\equiv2\mod 3$, we have a Red solution to $\mathcal{L}_k$, which is a contradiction.

    \textbf{Case 3}: $\Delta(1)=R$ and $\ell\geq3$ . Then $\Delta(k)=B$, $\Delta(k\ell)=R$, $\Delta(\ell)=B$, and $\Delta(\ell^2)=R$. We will show that $\Delta(\ell(\ell-1))=\Delta(\ell(\ell+1))=B$ and hence $\Delta(\ell-1)=\Delta(\ell+1)=R$. We start with $\ell(\ell-1)$. Let $\beta_1\in\{0,1,\ldots,\ell^2-\ell-2\}$ be such that $\ell^2-\ell-1$ divides $k(\ell-2)+\beta_1$ and let $\alpha_1=\ell[k(\ell-2)+\beta_1]/(\ell^2-\ell-1)$. Then since
    \[
    \underbrace{1+\cdots+1}_{\alpha_1\text{ times}}+\underbrace{(\ell-1)\ell+\cdots+(\ell-1)\ell}_{k-\alpha_1-\beta_1\text{ times}}+\underbrace{\ell^2+\cdots+\ell^2}_{\beta_1\text{ times}}=k\ell,
    \]
    we have $\Delta((\ell-1)\ell)=B$. Similarly, let $\beta_2\in\{0,1,\ldots,\ell^2+\ell-2\}$ be such that $\ell^2+\ell-1$ divides $k\ell-\beta_2$ and let $\alpha_2=\ell(k\ell-\beta_2)/(\ell^2+\ell-1)$. Then since
    \[
    \underbrace{1+\cdots+1}_{\alpha_2\text{ times}}+\underbrace{(\ell+1)\ell+\cdots+(\ell+1)\ell}_{k-\alpha_2-\beta_2\text{ times}}+\underbrace{\ell^2+\cdots+\ell^2}_{\beta_2\text{ times}}=k\ell,
    \]
    we have $\Delta((\ell+1)\ell)=B$.

    Now we divide this case into three subcases. We note that these cases are not mutually disjoint, but they cover all the scenarios.

    \textit{Subcase 2.1}: $k$ is even. Since
    \[
    \underbrace{(\ell-1)+\cdots+(\ell-1)}_{k/2\text{ times}}+\underbrace{(\ell+1)+\cdots+(\ell+1)}_{k/2\text{ times}}=k\ell,
    \]
    we have a Red solution to $\mathcal{L}_k$, which is a contradiction.

    \textit{Subcase 2.2}: $k$ and $\ell$ are both odd. Since
    \[
    \underbrace{(\ell-1)+\cdots+(\ell-1)}_{(k-\ell)/2}+\underbrace{(\ell+1)+\cdots+(\ell+1)}_{(k+\ell-2)/2\text{ times}}+1=k\ell,
    \]
    we have a Red solution to $\mathcal{L}_k$, which is a contradiction.

    \textit{Subcase 2.3}: $\ell$ is even. Then $\ell^2-\ell-1$ is odd. Let $\beta_3\in\{0,1,\ldots,\ell^2-2\ell-2\}$ be such that $\ell^2-2\ell-1$ divides $k(\ell-3)+2\beta_3$, and let $\alpha_3=\ell[k(\ell-3)+2\beta_3]/(\ell^2-2\ell-1)$. Since
    \[
    \underbrace{1+\cdots+1}_{\alpha_3\text{ times}}+\underbrace{(\ell-2)\ell+\cdots+(\ell-2)\ell}_{k-\alpha_3-\beta_3\text{ times}}+\underbrace{\ell^2+\cdots+\ell^2}_{\beta_3\text{ times}}=k\ell,
    \]
    we have $\Delta((\ell-2)\ell)=B$ and hence $\Delta(\ell-2)=R$. Notice that since $\Delta(\ell-1)=R$, we have $\Delta(k(\ell-1))=B$. Since
    \[
    \underbrace{\frac{1}{k(\ell-1)}+\cdots+\frac{1}{k(\ell-1)}}_{\ell-2\text{ times}}+\frac{1}{2k(\ell-1)}+\frac{1}{2k(\ell-1)}=\frac{1}{k},
    \]
    we have $\Delta(2k(\ell-1))=R$. Now since
    \[
    \underbrace{(\ell-2)+\cdots+(\ell-2)}_{k-(\ell-1)\text{ times}}+\underbrace{(\ell-1)+\cdots+(\ell-1)}_{(\ell-2)\text{ times}}+k\ell=2k(\ell-1),
    \]
    we have a Red solution to $\mathcal{L}_k$, which is a contradiction.
\end{proof}
\begin{remark}
    In the proof of Theorem~\ref{Theorem:L_kU_l}, we showed that $f(\mathcal{L}_k,\mathcal{U}_2)=4k$ for all $k\geq10$. By routine verification, we also confirm that $f(\mathcal{L}_k,\mathcal{U}_2)=4k$ for all $k\in[3,9]$ as shown in Table~\ref{Table4}. Hence, we have $f(\mathcal{L}_k,\mathcal{U}_2)=4k$ for all $k\geq 3$. Combining this with $f(\mathcal{L}_2,\mathcal{U}_2)=10$, the off-diagonal Rado numbers $f(\mathcal{L}_k,\mathcal{U}_2)$ are completely resolved for $k\in\mathbb{N}\backslash\{1\}$. In contrast, the off-diagonal Rado numbers $f(\mathcal{U}_k,\mathcal{U}_2)$ behave slightly differently. By the proof of Theorem~\ref{Theorem:U_kU_l}, we have $f(\mathcal{U}_k,\mathcal{U}_2)=4k$ for all $k\geq8$. Combining this with routine verification as shown in Table~\ref{Table5}, the off-diagonal Rado numbers $f(\mathcal{U}_k,\mathcal{U}_2)$ are also completely resolved for $k\in\mathbb{N}\backslash\{1\}$; however, we have $f(\mathcal{U}_3,\mathcal{U}_2)=24> 3\cdot2^2$ and $f(\mathcal{U}_5,\mathcal{U}_2)=24> 5\cdot2^2$. We note that $f(\mathcal{U}_2,\mathcal{U}_2)=f_2(\mathcal{U}_2)=60$, which was first computed by Myers and Parrish \cite[p.~12]{MP2018}.
\end{remark}

\begin{table}[H]
\renewcommand{\arraystretch}{1.5}
\centering
\begin{tabular}{|c|c|c|c|c|c|c|c|c|}
\hline
$k$&2&3&4&5&6&7&8&9\\\hline
$f(\mathcal{L}_k,\mathcal{U}_2)$&10&12&16&20&24&28&32&36\\\hline
\end{tabular}
\caption{Off-diagonal Rado numbers $f(\mathcal{L}_k,\mathcal{U}_2)$ for $k\in[2,9]$}\label{Table4}
\end{table}

\begin{table}[H]
\renewcommand{\arraystretch}{1.5}
\centering
\begin{tabular}{|c|c|c|c|c|c|c|}
\hline
$k$&2&3&4&5&6&7\\\hline
$f(\mathcal{U}_k,\mathcal{U}_2)$&60&24&16&24&24&28\\\hline
\end{tabular}
\caption{Off-diagonal Rado numbers $f(\mathcal{U}_k,\mathcal{U}_2)$ for $k\in[2,7]$}\label{Table5}
\end{table}

\section{Off-Diagonal Rado Numbers $f(\mathcal{L}_k,\mathcal{U}_\ell)$ for Large $\ell$}\label{Section:Large_l}
In this section, we prove some bounds for $f(\mathcal{L}_k,\mathcal{U}_\ell)$ when $\ell$ is sufficiently large and present some computational results for $f(\mathcal{L}_2,\mathcal{U}_\ell)$ and $f(\mathcal{L}_3,\mathcal{U}_\ell)$. We start with a lower bound that holds for all $k\leq\ell$.
\begin{theorem}\label{Theorem:LowerBound_kl}
Let $k,\ell\in\mathbb{N}\backslash\{1\}$ with $k\leq\ell$. We have $f(\mathcal{L}_k,\mathcal{U}_\ell)\geq k\ell+k-1$. Furthermore, if $k\ell+k-1$ is prime, then $f(\mathcal{L}_k,\mathcal{U}_\ell)\geq k\ell+k$.
\end{theorem}
\begin{proof}
We first prove that $f(\mathcal{L}_k,\mathcal{U}_\ell)\geq k\ell+k-1$. It suffices to construct a $2$-coloring of $[1,k\ell+k-2]$ with colors Red and Blue that has no Red solution to $\mathcal{L}_k$ and no Blue solution to $\mathcal{U}_\ell$. Consider the $2$-coloring
\[
\chi:[1,k\ell+k-2]\to\{R,B\}
\]
such that $\chi(a)=R$ for all $a\in[1,k-1]\cup[k\ell,k\ell+k-2]$ and $\chi(a)=B$ for all $a\in[k,k\ell-1]$.

Let $a_1,a_2,\ldots,a_{\ell+1}\in[k,k\ell-1]$ with $a_1\leq a_2\leq\cdots\leq a_{\ell+1}$. Then we have
\[
\sum_{i=2}^{\ell+1}\frac{1}{a_i}\geq\frac{\ell}{k\ell-1}>\frac{1}{k}\geq\frac{1}{a_1}.
\]
It follows that $\chi$ does not have a Blue solution to $\mathcal{U}_\ell$.

Now let $b_1,b_2,\ldots,b_{k+1}\in[1,k-1]\cup[k\ell,k\ell+k-2]$ with $b_1\leq b_2\leq\cdots\leq b_{k+1}$. There are four cases.

\textbf{Case 1}: $b_{k+1}\leq k-1$. Then we have
\[
\sum_{i=1}^kb_i\geq k\cdot1=k>b_{k+1}.
\]

\textbf{Case 2}: $b_1\geq k\ell$. Then we have
\[
\sum_{i=1}^kb_i\geq k\cdot k\ell>k\ell+k-2\geq b_{k+1}.
\]

\textbf{Case 3}: $b_{k+1}\geq k\ell$ and $b_k\leq k-1$. Since $\ell\geq k$, we have $\ell>k-1$ and hence
\[
\sum_{i=1}^k b_i\leq k(k-1)<k\ell\leq b_{k+1}.
\]

\textbf{Case 4}: $b_j\leq k-1$ and $b_{j+1}\geq k\ell$ for some $j\in[1,k-1]$. Then we have
\[
\sum_{i=1}^kb_i=\sum_{i=1}^{j}b_i+\sum_{i=j+1}^kb_i\geq j\cdot1+(k-j)k\ell\geq k\ell+k-1>b_{k+1}.
\]

It follows that $\chi$ does not have a Red solution to $\mathcal{L}_k$. This completes the proof that $f(\mathcal{L}_k,\mathcal{U}_\ell)\geq k\ell+k-1$.

Now suppose that $k\ell+k-1$ is prime. Consider the $2$-coloring
\[\chi':[1,k\ell+k-1]\to\{R,B\}\]
such that $\chi'(a)=R$ for all $a\in[1,k-1]\cup[k\ell,k\ell+k-2]$ and $\chi'(a)=B$ for all $a\in[k,k\ell-1]\cup\{k\ell+k-1\}$. Following the proof that $\chi$ does not have a Red solution to $\mathcal{L}_k$, we see that $\chi'$ does not have a Red solution to $\mathcal{L}_k$ either. It remains to show that $\chi'$ does not have a Blue solution to $\mathcal{U}_\ell$. Let $c_1,c_2,\ldots,c_{\ell+1}\in[k,k\ell-1]\cup\{k\ell+k-1\}$ with $c_1\leq c_2\leq\cdots\leq c_{\ell+1}$. There are four cases.

\textbf{Case A}: $c_{\ell+1}\leq k\ell-1$. Then we have 
\[
\sum_{i=2}^{\ell+1}\frac{1}{c_i}\geq\frac{\ell}{k\ell-1}>\frac{1}{k}\geq\frac{1}{c_1}.
\]

\textbf{Case B}: $c_1=k\ell+k-1$. Then we have
\[
\sum_{i=2}^{\ell+1}\frac{1}{c_i}=\frac{\ell}{k\ell+k-1}>\frac{1}{k\ell+k-1}=\frac{1}{c_1}.
\]

\textbf{Case C}: $c_1\leq k\ell-1$ and $c_2=k\ell+k-1$. Since $k\ell+k-1$ is prime and $\ell\geq2$, we have
\[
\sum_{i=2}^{\ell+1}\frac{1}{c_i}=\frac{\ell}{k\ell+k-1}\neq\frac{1}{c_1}.
\]

\textbf{Case D}: $c_j\leq k\ell-1$ and $c_{j+1}=k\ell+k-1$ for some $j\in[2,\ell]$. Suppose, by way of contradiction, that $\sum_{i=2}^{\ell+1}1/c_i=1/c_1$. Then we have $\sum_{i=j+1}^{\ell+1}1/c_i=1/c_1-\sum_{i=2}^j1/c_i$. It follows that
\[
\frac{\ell+1-j}{k\ell+k-1}=\frac{1}{c_1}-\sum_{i=2}^j\frac{1}{c_i}
\]
and hence $k\ell+k-1$ divides the least common multiple of $c_1,c_2,\ldots,c_j$. This is a contradiction because $c_1,c_2,\ldots,c_j<k\ell+k-1$ and $k\ell+k-1$ is prime.

It follows that $\chi'$ does not have a Blue solution to $\mathcal{U}_\ell$. This completes the proof that $f(\mathcal{L}_k,\mathcal{U}_\ell)\geq k\ell+k$ when $k\ell+k-1$ is prime.
\end{proof}
\begin{remark}
    For $k=2$, if $2\ell+1$ is prime, then we have $f(\mathcal{L}_2,\mathcal{U}_\ell)\geq2\ell+3$. This is because $\{1, 2\ell, 2\ell+2\}$ does not have a solution to $\mathcal{L}_2$ and $[2,2\ell-1]\cup\{2\ell+1\}$ does not have a solution to $\mathcal{U}_\ell$.
\end{remark}

Next, we note that the proof of Theorem~\ref{Theorem:U_kU_l} implies some upper bounds for $f(\mathcal{L}_2,\mathcal{U}_\ell)$ and $f(\mathcal{L}_3,\mathcal{U}_\ell)$.
\begin{corollary}
    For all sufficiently large $\ell\in\mathbb{N}$, we have $f(\mathcal{L}_2,\mathcal{U}_\ell)\leq 4\ell$ and $f(\mathcal{L}_3,\mathcal{U}_\ell)\leq 9\ell$.
\end{corollary}
\begin{proof}
We notice that, in the proof of the upper bound in Theorem~\ref{Theorem:U_kU_l}, the only identities used for $\mathcal{U}_\ell$ are identities of the form $\sum_{i=1}^\ell1/(a\ell)=1/a$ for some $a\in\mathbb{N}$. Since the previous identity is equivalent to $\sum_{i=1}^\ell a=a\ell$, we have $f(\mathcal{U}_k,\mathcal{L}_\ell)\leq k\ell^2$ for all $\ell\in\mathbb{N}\backslash\{1\}$ and sufficiently large $k$ relative to $\ell$. It follows that $f(\mathcal{L}_k,\mathcal{U}_\ell)\leq k^2\ell$ for all $k\in\mathbb{N}\backslash\{1\}$ and sufficiently large $\ell$ relative to $k$. Therefore, we have $f(\mathcal{L}_2,\mathcal{U}_\ell)\leq 4\ell$ and $f(\mathcal{L}_3,\mathcal{U}_\ell)\leq 9\ell$ for all sufficiently large $\ell\in\mathbb{N}$.
\end{proof}

Due to symmetry, Theorem~\ref{Theorem:U_kU_l} implies that $f(\mathcal{U}_k,\mathcal{U}_\ell)=k^2\ell$ for all sufficiently large $\ell$. However, unlike Theorem~\ref{Theorem:L_kU_l}, the off-diagonal Rado numbers $f(\mathcal{L}_k,\mathcal{U}_\ell)$ could be much smaller than $k^2\ell$ when $\ell$ is large. Computational results in Tables~\ref{Table2}~and~\ref{Table3} suggest that $f(\mathcal{L}_2,\mathcal{U}_\ell)$ and $f(\mathcal{L}_3,\mathcal{U}_\ell)$ could be very close to the lower bound in Theorem~\ref{Theorem:LowerBound_kl} when $\ell$ is sufficiently large. This is especially likely to hold for $f(\mathcal{L}_3,\mathcal{U}_\ell)$. For example, we have $f(\mathcal{L}_3,\mathcal{U}_6)=3\cdot6+3-1$, $f(\mathcal{L}_3,\mathcal{U}_7)=3\cdot7+3$, $f(\mathcal{L}_3,\mathcal{U}_9)=3\cdot9+3$, and $f(\mathcal{L}_3,\mathcal{U}_{10})=3\cdot10+3-1$.

\begin{table}[H]
\renewcommand{\arraystretch}{1.5}
\centering
\begin{tabular}{|c|c|c|c|c|c|c|c|c|c|}
\hline
$\ell$&2&3&4&5&6&7&8&9&10\\\hline
$f(\mathcal{L}_2,\mathcal{U}_\ell)$&10&15&12&20&16&20&21&21&27\\\hline
\end{tabular}
\caption{Off-diagonal Rado numbers $f(\mathcal{L}_2,\mathcal{U}_\ell)$ for $\ell\in[2,10]$}\label{Table2}
\end{table}

\begin{table}[H]
\renewcommand{\arraystretch}{1.5}
\centering
\begin{tabular}{|c|c|c|c|c|c|c|c|c|c|}
\hline
$\ell$&2&3&4&5&6&7&8&9&10\\\hline
$f(\mathcal{L}_3,\mathcal{U}_\ell)$&12&33&44&35&20&24&28&30&32\\\hline
\end{tabular}
\caption{Off-diagonal Rado numbers $f(\mathcal{L}_3,\mathcal{U}_\ell)$ for $\ell\in[2,10]$}\label{Table3}
\end{table}

Finally, the following result establishes a better upper bound for $f(\mathcal{L}_k,\mathcal{U}_\ell)$ when $k\geq4$ and $\ell$ is large.
\begin{theorem}
Let $k\in\mathbb{N}\backslash[1,3]$. If $\ell$ is sufficiently large relative to $k$, then we have $f(\mathcal{L}_k,\mathcal{U}_\ell)\leq 3k\ell$.
\end{theorem}
\begin{proof}
We will show that $f(\mathcal{L}_k,\mathcal{U}_\ell)\leq 3k\ell$ for all $\ell\geq k^2$. Let $\ell\geq k^2$. Suppose, by way of contradiction, that \[\Delta:[1,3k\ell]\to\{R,B\}\] is a $2$-coloring with colors Red and Blue that has no Red solution to $\mathcal{L}_k$ and no Blue solution to $\mathcal{U}_\ell$. Notice that, for any $a\in\mathbb{N}$ with $ka\leq3k\ell$, we must have $\Delta(a)=B$ or $\Delta(ka)=B$; and, for any $b\in\mathbb{N}$ with $\ell b\leq 3k\ell$, we must have $\Delta(b)=R$ or $\Delta(\ell b)=R$. We split the rest of the proof into four disjoint cases, depending on $\Delta(1)$, $\Delta(2)$, and $\Delta(3)$.

\textbf{Case 1}: $\Delta(1)=B$. Then we have $\Delta(\ell)=R$, $\Delta(k\ell)=B$, and $\Delta(k)=R$. We divide this case into three subcases, which are not mutually disjoint.

\textit{Subcase 1.1}: $\ell$ is even. Since
\[
\underbrace{k+\cdots+k}_{k-1\text{ times}}+\ell=\ell+(k-1)k
\]
and
\[
\underbrace{k+\cdots+k}_{k-1\text{ times}}+[\ell-(k-1)k]=\ell,
\]
we have $\Delta(\ell+(k-1)k)=\Delta(\ell-(k-1)k)=B$. Since
\[
\underbrace{\frac{1}{\ell+(k-1)k}+\cdots+\frac{1}{\ell+(k-1)k}}_{[\ell+(k-1)k]/2\text{ times}}+\underbrace{\frac{1}{\ell-(k-1)k}+\cdots+\frac{1}{\ell-(k-1)k}}_{[\ell-(k-1)k]/2\text{ times}}=\frac{1}{1},
\]
we have a Blue solution $\mathcal{U}_\ell$, which is a contradiction.

\textit{Subcase 1.2}: $\Delta(k+1)=B$. Then we have $\Delta((k+1)\ell)=R$. Since
\[
\underbrace{\ell+\cdots+\ell}_{k-1\text{ times}}+2\ell=(k+1)\ell,
\]
we have $\Delta(2\ell)=B$ and hence $\Delta(2)=R$, $\Delta(2k)=B$, and $\Delta(2k\ell)=R$. Since
\[
\underbrace{\ell+\cdots+\ell}_{k-1\text{ times}}+(k+1)\ell=2k\ell,
\]
we have a Red solution to $\mathcal{L}_k$, which is a contradiction.

\textit{Subcase 1.3}: $\ell$ is odd and $\Delta(k+1)=R$. Since
\[
\underbrace{k+\cdots+k}_{k-2\text{ times}}+(k+1)+\ell=\ell+(k-1)k+1
\]
and
\[
\underbrace{k+\cdots+k}_{k-2\text{ times}}+(k+1)+[\ell-(k-1)k-1]=\ell,
\]
we have $\Delta(\ell+(k-1)k+1)=\Delta(\ell-(k-1)k-1)=B$. Now since
\[
\underbrace{\frac{1}{\ell+(k-1)k+1}+\cdots+\frac{1}{\ell+(k-1)k+1}}_{[\ell+(k-1)k+1]/2\text{ times}}+\underbrace{\frac{1}{\ell-(k-1)k-1}+\cdots+\frac{1}{\ell-(k-1)k-1}}_{[\ell-(k-1)k-1]/2\text{ times}}=\frac{1}{1},
\]
we have a Blue solution $\mathcal{U}_\ell$, which is a contradiction.

\textbf{Case 2}: $\Delta(1)=\Delta(2)=R$. Then we have $\Delta(k)=\Delta(2k)=B$ and hence $\Delta(k\ell)=\Delta(2k\ell)=R$. Since
\[
\frac{1}{2k}+\underbrace{\frac{1}{2k(\ell-1)}+\cdots+\frac{1}{2k(\ell-1)}}_{\ell-1\text{ times}}=\frac{1}{k},
\]
we have $\Delta(2k(\ell-1))=R$. Since
\[
\underbrace{2+\cdots+2}_{k-3\text{ times}}+3+3+2k(\ell-1)=2k\ell,
\]
we have $\Delta(3)=B$. It follows that $\Delta(3\ell)=R$, $\Delta(3k\ell)=B$, and $\Delta(3k)=R$. Since
\[
\underbrace{1+\cdots+1}_{k-4\text{ times}}+2+2+3k+2k(\ell-2)=2k\ell,
\]
we have $\Delta(2k(\ell-2))=B$. Since
\[
\frac{1}{4k}+\frac{1}{4k}+\underbrace{\frac{1}{2k(\ell-2)}+\cdots+\frac{1}{2k(\ell-2)}}_{\ell-2\text{ times}}=\frac{1}{k},
\]
we have $\Delta(4k)=R$. Since
\[
\underbrace{1+\cdots+1}_{k-2\text{ times}}+2+3k=4k,
\]
we have a Red solution to $\mathcal{L}_k$, which is a contradiction.

\textbf{Case 3}: $\Delta(1)=R$, $\Delta(2)=B$, and $\Delta(3)=R$. Then we have $\Delta(k)=\Delta(3k)=B$, $\Delta(2\ell)=R$, $\Delta(k\ell)=\Delta(3k\ell)=R$, $\Delta(2k\ell)=B$, and $\Delta(2k)=R$. In this case, $k$ is odd because if $k$ is even, then since
\[
\underbrace{1+\cdots+1}_{k/2\text{ times}}+\underbrace{3+\cdots+3}_{k/2\text{ times}}=2k,
\]
we would have a Red solution to $\mathcal{L}_k$, which is a contradiction. Now since
\[
\underbrace{1+\cdots+1}_{(k+1)/2\text{ times}}+\underbrace{3+\cdots+3}_{(k-3)/2\text{ times}}+4=2k,
\]
we have $\Delta(4)=B$ and hence $\Delta(4\ell)=R$. Since
\[
\underbrace{2\ell+\cdots+2\ell}_{k-2\text{ times}}+4\ell+k\ell=3k\ell,
\]
we have a Red solution to $\mathcal{L}_k$, which is a contradiction.

\textbf{Case 4}: $\Delta(1)=R$ and $\Delta(2)=\Delta(3)=B$. Then we have $\Delta(k)=B$, $\Delta(3\ell)=R$, $\Delta(3k\ell)=B$, $\Delta(3k)=R$, and $\Delta(3k^2)=B$. Since
\[
\underbrace{\frac{1}{3k^2}+\cdots+\frac{1}{3k^2}}_{2k\text{ times}}+\underbrace{\frac{1}{3k(\ell-2k)}+\cdots+\frac{1}{3k(\ell-2k)}}_{\ell-2k\text{ times}}=\frac{1}{k},
\]
we have $\Delta(3k(\ell-2k))=R$. Since
\[
\underbrace{3\ell+\cdots+3\ell}_{k-2\text{ times}}+(3\ell-3k^2)+(3\ell-3k^2)=3k(\ell-2k),
\]
we have $\Delta(3\ell-3k^2)=B$. Since
\[
\underbrace{\frac{1}{6k^2}+\cdots+\frac{1}{6k^2}}_{k^2\text{ times}}+\underbrace{\frac{1}{3\ell-3k^2}+\cdots+\frac{1}{3\ell-3k^2}}_{\ell-k^2\text{ times}}=\frac{1}{2},
\]
we have $\Delta(6k^2)=R$ and hence $\Delta(6k)=B$. Since
\[
\frac{1}{6k}+\frac{1}{6k}+\frac{1}{6k}+\frac{1}{6k}+\underbrace{\frac{1}{3k(\ell-4)}+\cdots+\frac{1}{3k(\ell-4)}}_{\ell-4\text{ times}}=\frac{1}{k},
\]
we have $\Delta(3k(\ell-4))=R$. Since
\[
(3\ell-3k)+(3\ell-3k)+(3\ell-3k)+(3\ell-3k)+\underbrace{3\ell+\cdots+3\ell}_{k-4\text{ times}}=3k(\ell-4),
\]
we have $\Delta(3\ell-3k)=B$. Now since
\[
\underbrace{\frac{1}{6k}+\cdots+\frac{1}{6k}}_{k\text{ times}}+\underbrace{\frac{1}{3\ell-3k}+\cdots+\frac{1}{3\ell-3k}}_{\ell-k\text{ times}}=\frac{1}{2},
\]
we have a Blue solution to $\mathcal{U}_\ell$, which is a contradiction.
\end{proof}

\section{Concluding Remarks}\label{Section:Concluding}
We conclude by posing two open problems. The first problem is about finding a better upper bound for $f(\mathcal{L}_k,\mathcal{U}_\ell)$ when $\ell$ is sufficiently large.
\begin{oproblem}
    Let $k\in\mathbb{N}\backslash\{1\}$. Is it true that $f(\mathcal{L}_k,\mathcal{U}_\ell)\leq(k+1)\ell$ for all sufficiently large $\ell$?
\end{oproblem}

The second problem is about $f(\mathcal{L}_k,\mathcal{U}_\ell)$ for all $k>\ell\geq3$. Our preliminary computational results suggest that if $k>\ell\geq3$ then $f(\mathcal{L}_k,\mathcal{U}_\ell)=k\ell(\ell-h+1)$ for some $h\in[1,\ell]$.
\begin{oproblem}
    Is it true that, for all $k,\ell\in\mathbb{N}\backslash\{1,2\}$ with $k>\ell$, we have $f(\mathcal{L}_k,\mathcal{U}_\ell)=k\ell(\ell-h+1)$ for some $h\in[1,\ell]$?
\end{oproblem}

\section*{Acknowledgments}
This paper is based on the work conducted as an undergraduate research project under the mentorship of the first author. We thank Community College of Aurora for providing the facilities and resources that supported this research.

\end{document}